\documentclass{amsart}

\usepackage[T1]{fontenc}
\usepackage{lmodern}
\usepackage{amsmath,amssymb,amsthm}
\usepackage[colorlinks=true,linkcolor=red,citecolor=red,urlcolor=blue]{hyperref}

\newtheorem{theorem}{Theorem}[section]
\newtheorem{lemma}[theorem]{Lemma}
\newtheorem{proposition}[theorem]{Proposition}
\newtheorem{corollary}[theorem]{Corollary}
\newtheorem{question}[theorem]{Question}
\theoremstyle{definition}
\newtheorem{definition}[theorem]{Definition}
\newtheorem{example}[theorem]{Example}
\newtheorem{remark}[theorem]{Remark}

\numberwithin{equation}{section}
\newcommand{\cH}{\mathcal{H}}
\newcommand{\cK}{\mathcal{K}}
\newcommand{\cB}{\mathcal{B}}
\newcommand{\cD}{\mathcal{D}}
\newcommand{\cE}{\mathcal{E}}
\newcommand{\cL}{\mathcal{L}}
\newcommand{\cS}{\mathcal{S}}
\newcommand{\cF}{\mathcal{F}}
\newcommand{\bM}{\mathbb{M}}
\newcommand{\bT}{\mathbb{T}}
\newcommand{\bC}{\mathbb{C}}
\newcommand{\bN}{\mathbb{N}}
\newcommand{\bR}{\mathbb{R}}
\newcommand{\bZ}{\mathbb{Z}}
\newcommand{\ip}[2]{\langle #1, #2\rangle}
\newcommand{\tU}{\widetilde{U}}
\newcommand{\tphi}{\widetilde{\phi}}
\DeclareMathOperator{\diag}{diag}
\DeclareMathOperator{\tr}{tr}
\DeclareMathOperator{\spn}{span}
\renewcommand{\Re}{\operatorname{Re}}
\renewcommand{\Im}{\operatorname{Im}}
\newcommand{\avg}{\frac{1}{2\pi}\int_{-\pi}^{\pi}}

\begin{document}

\title[The commuting dilation constant for pairs is at most $\pi/2$]{The universal commuting dilation constant\\ for pairs is at most $\pi/2$}

\author{Atanu Dhang}
\address{School of Mathematical and Computational Sciences, Indian Association for the Cultivation of Science, 2A and 2B Raja S C Mullick Road, Jadavpur, Kolkata-700032, India}
\email{atanudhang@gmail.com, smcsad2713@iacs.res.in}

\author{Mithun Mukherjee}
\address{School of Mathematical and Computational Sciences, Indian Association for the Cultivation of Science, 2A and 2B Raja S C Mullick Road, Jadavpur, Kolkata-700032, India}
\email{mithunmukh@gmail.com, mithun.mukherjee@iacs.res.in}


\date{}

\begin{abstract}
Let $C_2$ be the universal commuting dilation constant for pairs of
contractions. It is known that $C_2 \ge c_{\theta_s} \approx 1.5438$, where
$c_{\theta_s}$ is the dilation constant of $e^{i\theta_s}$-commuting unitaries
at the silver mean $\theta_s$. We prove that $C_2 \le \pi/2$ by an explicit commuting unitary dilation
of every pair $(A, AD)$ with $A$ unitary and $D$ diagonal unitary, built from
the half-angle function. This improves Thompson's bound $2/\sqrt{\varphi}$,
where $\varphi$ is the golden ratio. A discrete version gives
$c(A,B) \le n\sin(\pi/(2n))$ for all contractions $A, B \in \bM_n$, which is
sharp for $n = 2$. We show that $\pi/2$ is optimal for this averaging method
when the relevant spectrum is dense. Next, we show that
$\gamma_n = \sup_U c(J_n, U^*J_nU)$, with $J_n$ the nilpotent Jordan block,
increases to $C_2$. We compute $\gamma_2 = (1+\sqrt2)/2$ and bound
$c(J_n, U^*J_nU)$ for diagonal and Fourier unitaries $U$ in terms of the
constants $c_\theta$. Numerical computations suggest 
$C_2 = c_{\theta_s}$.
\end{abstract}

\maketitle

\section{Introduction}

Let $\cB(\cH)$ be the algebra of all bounded linear maps on a Hilbert space $\cH$. If $\cH$ is an $n$-dimensional Hilbert space, we identify $\cB(\cH)$ with $\bM_n$, the space of all $n\times n$ complex matrices. An operator $T\in\cB(\cH)$ is said to be a \emph{contraction} if $\|T\|\le 1$. Let $\cH\subseteq\cK$ be Hilbert spaces and $P_\cH$ the orthogonal projection of $\cK$ onto $\cH$. An operator $N\in\cB(\cK)$ is said to be a \emph{dilation} of $T\in\cB(\cH)$ if $T=P_\cH N|_\cH$.

In 1950, Halmos \cite{Hal50} showed that every contraction has a unitary dilation. In 1963, Ando \cite{And63} proved that every pair of commuting contractions has a dilation to a pair of commuting unitaries. For a pair of contractions which do not commute, such a dilation does not exist in general: if a unitary $N$ dilates a unitary $A$, then $\|P_\cH Nx\|=\|x\|=\|Nx\|$ gives $Nx=Ax$ for $x\in\cH$, so two non-commuting unitaries have no commuting unitary dilation. However, after scaling, every pair of contractions admits a commuting unitary dilation. This leads to the following notion. Let $A,B\in\cB(\cH)$. The \emph{commuting dilation constant} of $(A,B)$, denoted by $c(A,B)$, is defined as
\[
c(A,B)=\inf\bigl\{C\ge 0:\ A=CV^*N_1V,\ B=CV^*N_2V\bigr\},
\]
where the infimum is taken over all Hilbert spaces $\cK$, all isometries $V\colon\cH\to\cK$ and all pairs of commuting unitaries $N_1,N_2\in\cB(\cK)$. The \emph{universal commuting dilation constant} is defined as
\[
C_2=\sup\bigl\{c(A,B):\ A,B \text{ contractions on some Hilbert space}\bigr\}.
\]
Thus $C_2$ measures the price of dropping commutativity in Ando's theorem. We follow the notation of \cite{GPSS21,GSS25,Tho26}.

Dilation constants of this type were studied for tuples of self-adjoint contractions, in connection with the matrix cube problem and inclusions of matrix convex sets, by Helton, Klep, McCullough and Schweighofer \cite{HKMS19} and by Davidson, Dor-On, Shalit and Solel \cite{DDSS17}. In particular, Passer, Shalit and Solel \cite{PSS18} showed that every $d$-tuple of self-adjoint contractions can be dilated to a $d$-tuple of commuting self-adjoint operators of norm at most $\sqrt d$. For the analogous constant $C_d$ of $d$-tuples of arbitrary contractions, it is not hard to see that $C_d\le d$ (see \cite[Section~1.2]{GSS25}), and Passer \cite[Theorem~4.4]{Pas19} proved that $C_d\le\sqrt{2d}$. For $d=2$, both bounds give $C_2\le 2$, and this was the best known rigorous upper bound for some time (see \cite[Section~1.2]{GSS25}). Let $\theta\in\bR$. Two unitaries $u,v$ are said to be \emph{$e^{i\theta}$-commuting} if $vu=e^{i\theta}uv$. In 2022, Gerhold and Shalit \cite{GS22} studied the constant $c_\theta$, the smallest $c$ such that every pair of $e^{i\theta}$-commuting unitaries has a commuting normal dilation of norm at most $c$. So, $C_2\ge c_\theta$ for every $\theta\in\bR$ (see Proposition~\ref{prop:lower}). Following \cite{GS22}, let $\theta_s=2\pi(\sqrt2-1)$, the so-called silver mean. The computations of Gerhold and Shalit \cite[Section~7]{GS22} give $c_{\theta_s}\approx 1.5437772$, with an error of less than $10^{-7}$, and hence there is strong evidence that $C_2\ge c_{\theta_s}\approx 1.5438$. In addition, they proved the closed form $c_{4\pi/5}=4/\varphi^2\approx 1.5279$, where $\varphi=(1+\sqrt5)/2$ is the golden ratio, which gives the fully analytic bound $C_2\ge 1.5279$. Their computations also suggest that $c^\star:=\sup_{\theta\in\bR}c_\theta\approx 1.54378$, and they conjecture that the supremum is attained at $\theta_s$, that is, $c^\star=c_{\theta_s}$. Gerhold, Scherer and Shalit \cite{GSS25} combined rigorous limit theorems with numerical experiments to give evidence that $C_2\le 2\sqrt{2/3}\approx 1.633$, which they conjecture to hold. Recently, Thompson \cite{Tho26} proved that $C_2\le 2/\sqrt{\varphi}\approx 1.5723$. The exact value of $C_2$ remains unknown.

The present article aims to investigate $C_2$ through explicit dilations. First, for every unitary $A\in\bM_m$ and every diagonal unitary $D\in\bM_m$, we construct an explicit commuting unitary dilation of the pair $(A,AD)$ with constant $\pi/2$. The dilation is obtained by averaging, over an angle $s$, two commuting unitary multiplication operators built from the $2\pi$-periodic half-angle function. Every pair of unitary matrices $(P,Q)$ is unitarily equivalent to such a pair, with $D$ the diagonalization of $P^*Q$, and every pair of contractions is a compression of a pair of unitaries by the theorem of Halmos. Using this, we obtain our first main result: for every pair of contractions $(A,B)$ on a Hilbert space, the constant $\pi/2$ is admissible. In particular,
\[
1.5438\approx c_{\theta_s}\le C_2\le\frac{\pi}{2}\approx 1.5708,
\]
which improves the upper bound $2/\sqrt{\varphi}$ of \cite{Tho26}. Thus $C_2$ is determined up to an error of less than $0.028$. To the best of our knowledge, the bound $\pi/2$ is new. Combined with a recursion of Thompson \cite[Theorem~3.6]{Tho26}, it also gives $C_3\le2.0243$ (Remark~\ref{rem:C3}). We give two proofs of this bound. The first one is the averaging over an angle described above (Theorem~\ref{thm:dilation}). The second one is finite: if the spectrum of $P^*Q$ has at most $m$ points, we construct, from the spectral projections of $P^*Q$, an explicit commuting unitary dilation of $(P,Q)$ on at most $m$ copies of the underlying Hilbert space with constant $m\sin(\pi/(2m))<\pi/2$ (Proposition~\ref{prop:finite}). Both proofs average the same family of commuting unitaries; they differ only in the averaging, which is uniform over all angles in the first proof and uses one angle for each gap of the spectrum of $P^*Q$ in the second. Since a unitary in $\bM_n$ has at most $n$ eigenvalues, this gives the sharper bound $c(A,B)\le n\sin(\pi/(2n))$ for all contractions $A,B\in\bM_n$, which is attained for $n=2$. Since $3\sin(\pi/6)=\frac32<4/\varphi^2\le C_2$, the constant $C_2$ cannot be approached by pairs of matrices of size at most $3$ (Remark~\ref{rem:small}). We also show that the constant $\pi/2$ is optimal for every dilation obtained by the averaging method of this article whenever the spectrum of the relevant unitary is dense in the unit circle (Proposition~\ref{prop:optimal}).

Let $J_n$ be the Jordan block of size $n$ with all eigenvalues $0$. The matricial range of $J_n$ and unital contractive maps on the operator system generated by $J_n$ were studied in \cite{DDM26}. We investigate $C_2$ through the pairs $(J_n,U^*J_nU)$, where $U\in\bM_n$ is unitary. For $n\in\bN$, we define $\gamma_n=\sup\{c(J_n,U^*J_nU): U\in\bM_n \text{ unitary}\}$. We show that the sequence $(\gamma_n)$ is nondecreasing and converges to $C_2$ (Theorem~\ref{thm:limit}). In particular, since $C_2\ge c^\star$, the equality $C_2=c^\star$ holds if and only if $c(J_n,U^*J_nU)\le c^\star$ for all $n\in\bN$ and all unitary $U\in\bM_n$.

We then study two families of unitaries $U$, which are suggested by the $e^{i\theta}$-commuting pairs behind the lower bound $C_2\ge c^\star$. For diagonal $U$, the pairs $(J_n,U^*J_nU)$ are compressions of pairs $(S,D^*SD)$, where $S$ is the backward shift and $D$ is a diagonal unitary, and suitable $D$ give compressions of $e^{i\theta}$-commuting unitaries; this yields $\gamma_n\ge\cos(\pi/(n+1))\,c^\star$ (Proposition~\ref{prop:qcomm}). For the Fourier matrices $F_p=(e^{2\pi ipjk/n}/\sqrt n)_{j,k=0}^{n-1}$ with $p$ coprime to $n$, the pair $(J_n,F_p^*J_nF_p)$ is a rank-one perturbation of the clock and shift pair, and we show that $(1-\frac1n)\,c_{2\pi p/n}\le c(J_n,F_p^*J_nF_p)\le c_{2\pi p/n}$. These pairs are not unitarily equivalent to any pair $(J_n,D^*J_nD)$ with $D$ diagonal, and their constants tend to $c_{\theta_s}$ when $2\pi p/n\to\theta_s$ (Proposition~\ref{prop:fourier}). Both families are significant for small $n$: we show that $\gamma_2=\frac{1+\sqrt2}2$, attained at the Fourier matrix $F_1$, whereas diagonal unitaries give only the value $1$ (Proposition~\ref{prop:gamma2}), and for $n=3$ a diagonal unitary gives $\gamma_3\ge\sqrt2$, and our numerical search found no unitary $U\in\bM_3$ with $c(J_3,U^*J_3U)>\sqrt2$. More generally, we could not find numerically any unitary $U$ for which $c(J_n,U^*J_nU)$ exceeds $c_{\theta_s}$ (Remark~\ref{rem:numerics}). For diagonal $U$, the computed values approach $c_{\theta_s}$
from below as $n$ grows, and for the maximizers, the phases of the weights of the weighted shift $ U^*J_nU$ have nearly constant increments close to $\theta_s$. This suggests that $C_2=c_{\theta_s}$.

The article is organized as follows. Section~\ref{sec:prelim} contains preliminaries, including the lower bound $C_2\ge c_\theta$ (Proposition~\ref{prop:lower}) and a lower bound for $c(A,B)$ by positive matrix inequalities (Lemma~\ref{lem:A1}), which is sharp for matrices (Proposition~\ref{prop:sharp}). In Section~\ref{sec:dilation}, we construct the dilation of $(A,AD)$ and prove that $C_2\le\pi/2$. In Section~\ref{sec:reduction}, we prove that $\gamma_n$ increases to $C_2$. Section~\ref{sec:variants} contains the finite version of the averaging method and the optimality of $\pi/2$ for this method. In Section~\ref{sec:special}, we study diagonal and Fourier unitaries, and we conclude with two questions.

\section{Preliminaries}\label{sec:prelim}

Throughout, all Hilbert spaces are complex and the inner product $\ip{x}{y}$ is conjugate-linear in $x$ and linear in $y$. A bounded linear map $V\colon\cH_1\to\cH_2$ is said to be an \emph{isometry} if $V^*V=I$. If $V$ is an isometry and $T\in\cB(\cH_2)$, then $V^*TV$ is called the \emph{compression} of $T$ by $V$. If $\cH_1\subseteq\cH_2$ is a closed subspace, the \emph{inclusion} $Vx=x$ is an isometry with $V^*y=P_{\cH_1}y$, so $V^*TV=P_{\cH_1}T|_{\cH_1}$. We denote by $e_0,\dots,e_{m-1}$ the standard basis of $\bC^m$, so that the indices start from $0$. For $d_0,\dots,d_{m-1}\in\bC$, $\diag(d_0,\dots,d_{m-1})$ denotes the diagonal matrix with diagonal entries $d_0,\dots,d_{m-1}$. Let $J_n,X_m$ be the Jordan block and the cyclic shift, that is,
\begin{equation}\label{eq:JX}
\begin{aligned}
J_ne_k&=e_{k-1}\quad(1\le k\le n-1), & J_ne_0&=0,\\
X_me_k&=e_{k-1}\quad(1\le k\le m-1), & X_me_0&=e_{m-1}.
\end{aligned}
\end{equation}
Note that $X_m$ is unitary. Let
\begin{equation}\label{eq:Z}
Z_m=\diag(1,e^{2\pi i/m},\dots,e^{2\pi i(m-1)/m}).
\end{equation}
Then $X_mZ_m=e^{2\pi i/m}Z_mX_m$. For $\theta\in\bR$, let $(u_\theta,v_\theta)$ be the universal pair of $e^{i\theta}$-commuting unitaries, that is, the generators of the universal C$^*$-algebra generated by two unitaries $u,v$ with $vu=e^{i\theta}uv$. Thus, for every pair $(a,b)$ of $e^{i\theta}$-commuting unitaries, there is a unital $*$-homomorphism from $C^*(u_\theta,v_\theta)$ onto $C^*(a,b)$ with $u_\theta\mapsto a$ and $v_\theta\mapsto b$. By \cite{GS22},
\begin{equation}\label{eq:ctheta}
c_\theta=\frac4{\|u_\theta+u_\theta^*+v_\theta+v_\theta^*\|}.
\end{equation}
If $\theta=2\pi p/q$ with $p\in\bZ$ and $q\in\bN$ coprime, then $\|u_\theta+u_\theta^*+v_\theta+v_\theta^*\|=\|X_q+X_q^*+Z_q^p+Z_q^{-p}\|$ by \cite[(1.1)]{BZ05}, and hence
\begin{equation}\label{eq:cthetaq}
c_{2\pi p/q}=\frac4{\|X_q+X_q^*+Z_q^p+Z_q^{-p}\|}.
\end{equation}

\begin{proposition}[{\cite[Section~7]{GS22}}]\label{prop:lower}
The universal commuting dilation constant
$C_2\ge c_\theta$ for every $\theta\in\bR$. Hence $C_2\ge c^\star\ge c_{\theta_s}$, where $\theta_s=2\pi(\sqrt2-1)$. In particular, $C_2\ge c_{4\pi/5}=4/\varphi^2\approx1.5279$, and numerically $C_2\ge c_{\theta_s}\approx1.5438$.
\end{proposition}

The value $c_{\theta_s}\approx1.5438$ is computed in \cite[Section~7]{GS22}, and $c_{4\pi/5}=4/(\varphi+1)=4/\varphi^2$ is proved in \cite[Example~7.3]{GS22}. On the other hand, the norm estimates of Boca and Zaharescu \cite[(1.13), (1.14)]{BZ05} give $\|u_\theta+u_\theta^*+v_\theta+v_\theta^*\|\ge2.567$ for every $\theta\in\bR$, and hence, by \eqref{eq:ctheta}, $c^\star\le4/2.567<1.5583$. Moreover, by \eqref{eq:cthetaq}, every rational angle gives a lower bound for $C_2$ from a single matrix norm; this is how $c_{\theta_s}$ is computed in \cite[Section~7]{GS22}.

For a unitary $U\in\bM_n$, we write $\tU=\diag(U,1)\in\bM_{n+1}$, that is, $\tU$ acts as $U$ on $\spn\{e_0,\dots,e_{n-1}\}$ and $\tU e_n=e_n$.

\begin{definition}[Admissible constant]\label{def:adm}
Let $A,B\in\cB(\cH)$ and $C\ge 0$. We say that $C$ is \emph{admissible} for $(A,B)$, and write $(A,B)\in\cD_C$, if there exist a Hilbert space $\cK$, an isometry $V\colon\cH\to\cK$ and commuting unitaries $N_1,N_2\in\cB(\cK)$ such that
\begin{equation}\label{eq:adm}
A=C\,V^*N_1V,\qquad B=C\,V^*N_2V.
\end{equation}
Then $c(A,B)=\inf\{C\ge 0:(A,B)\in\cD_C\}$.
\end{definition}

The following lemma shows that admissible constants pass to compressions.

\begin{lemma}\label{lem:compression}
Let $A,B\in\cB(\cH')$ and $R\colon\cH\to\cH'$ be an isometry. If $(A,B)\in\cD_C$, then $(R^*AR,R^*BR)\in\cD_C$. In particular, $c(R^*AR,R^*BR)\le c(A,B)$, and $c(U^*AU,U^*BU)=c(A,B)$ for every unitary $U\in\cB(\cH')$.
\end{lemma}

\begin{proof}
Suppose $A=CV^*N_1V$ and $B=CV^*N_2V$ for some Hilbert space $\cK$, an isometry $V\colon\cH'\to\cK$ and commuting unitaries $N_1,N_2\in\cB(\cK)$. Then
\[
R^*AR=C\,R^*V^*N_1VR=C\,(VR)^*N_1(VR),\qquad R^*BR=C\,(VR)^*N_2(VR).
\]
Check that $VR\colon\cH\to\cK$ is an isometry, since $(VR)^*VR=R^*V^*VR=R^*R=I$. Therefore, $(R^*AR,R^*BR)\in\cD_C$, which implies
\[
\{C\ge0:(A,B)\in\cD_C\}\subseteq\{C\ge0:(R^*AR,R^*BR)\in\cD_C\}.
\]
Hence $c(R^*AR,R^*BR)\le c(A,B)$. Now let $U\in\cB(\cH')$ be unitary. Applying this inequality first with the isometry $R=U$, and then, to the pair $(U^*AU,U^*BU)$, with the isometry $R=U^*$, we get
\[
c(A,B)\ge c(U^*AU,U^*BU)\ge c(UU^*AUU^*,UU^*BUU^*)=c(A,B).
\]
Therefore $c(U^*AU,U^*BU)=c(A,B)$.
\end{proof}

Multiplying the equations in \eqref{eq:adm} by $r>0$ shows that $(A,B)\in\cD_C$ if and only if $(rA,rB)\in\cD_{rC}$; hence $c(rA,rB)=r\,c(A,B)$. We refer to this as \emph{scaling}. The following lemma is the main property of admissible constants that we need.

\begin{lemma}[Convexity]\label{lem:convex}
Let $A,B,A',B'\in\cB(\cH)$ and $C\ge0$. If $(A,B),(A',B')\in\cD_C$ and $0\le t\le 1$, then $(tA+(1-t)A',\,tB+(1-t)B')\in\cD_C$.
\end{lemma}

\begin{proof}
Let $(A,B)=C\,(V_1^*N_1V_1,\allowbreak V_1^*N_2V_1)$ on $\cK_1$ and $(A',B')=C\,(V_2^*N_1'V_2,\allowbreak V_2^*N_2'V_2)$ on $\cK_2$. On $\cK_1\oplus\cK_2$, consider the commuting unitaries $\widehat N_j=N_j\oplus N_j'$ and the map $Vx=(\sqrt t\,V_1x,\sqrt{1-t}\,V_2x)$. Then $V^*V=tI+(1-t)I=I$, $C\,V^*\widehat N_1V=tA+(1-t)A'$ and $C\,V^*\widehat N_2V=tB+(1-t)B'$.
\end{proof}

Moreover, if $(A,B)\in\cD_C$ and $C'>C$, then $(A,B)\in\cD_{C'}$. We refer to this as \emph{monotonicity}. Indeed, if $C=0$, then $(A,B)=(0,0)\in\cD_{C'}$. If $C>0$, then $(\frac{C'}{C}A,\frac{C'}{C}B)\in\cD_{C'}$ by scaling, and Lemma~\ref{lem:convex} with $t=C/C'$ and $(A',B')=(0,0)\in\cD_{C'}$ gives $(A,B)\in\cD_{C'}$.

We recall the unitary dilation of Halmos \cite{Hal50} in the following form.

\begin{lemma}[\cite{Hal50}]\label{lem:halmos}
Let $T\in\bM_m$ be a contraction, and let $D_T=(I-T^*T)^{1/2}$ and $D_{T^*}=(I-TT^*)^{1/2}$. Then
\[
U_T=\begin{pmatrix} T & D_{T^*}\\ D_T & -T^*\end{pmatrix}\in\bM_{2m}
\]
is unitary, and $V_0^*U_TV_0=T$, where $V_0\colon\bC^m\to\bC^m\oplus\bC^m$ is defined by $V_0x=(x,0)$.
\end{lemma}

To pass from matrices to operators on an arbitrary Hilbert space, we use the language of completely positive maps. Let $\bT=\{\zeta\in\bC:|\zeta|=1\}$ be the unit circle, $\bT^2=\bT\times\bT$ the torus, $z,w$ the coordinate functions on $\bT^2$, and $C(\bT^2)$ the $C^*$-algebra of all continuous functions on $\bT^2$. We recall the following two facts.

\begin{lemma}[\cite{Sti55}, {\cite[Theorem~4.1]{Pau02}}]\label{lem:stinespring}
Let $\phi\colon C(\bT^2)\to\cB(\cH)$ be a unital completely positive map. Then there exist a Hilbert space $\cK$, a unital $*$-homomorphism $\rho\colon C(\bT^2)\to\cB(\cK)$ and an isometry $V\colon\cH\to\cK$ such that $\phi(f)=V^*\rho(f)V$ for all $f\in C(\bT^2)$. Conversely, for commuting unitaries $N_1,N_2\in\cB(\cK)$, the Gelfand theory of the abelian $C^*$-algebra generated by $N_1$ and $N_2$ \cite[\S VIII.2]{Con90} gives a unital $*$-homomorphism $\rho\colon C(\bT^2)\to\cB(\cK)$ with $\rho(z)=N_1$ and $\rho(w)=N_2$, and every $*$-homomorphism is completely positive.
\end{lemma}

\begin{lemma}[{\cite[Chapter~7]{Pau02}}]\label{lem:compact}
The set of all completely positive maps $\phi\colon C(\bT^2)\to\cB(\cH)$ with $\|\phi\|\le 1$ is compact in the point-weak$^*$ topology.
\end{lemma}

The following lemma connects admissible constants with completely positive maps.

\begin{lemma}\label{lem:ucp}
Let $A,B\in\cB(\cH)$ and $C>0$. Then $(A,B)\in\cD_C$ if and only if there exists a unital completely positive map $\phi\colon C(\bT^2)\to\cB(\cH)$ such that $\phi(z)=A/C$ and $\phi(w)=B/C$.
\end{lemma}

\begin{proof}
If $A=CV^*N_1V$ and $B=CV^*N_2V$, then $\phi=V^*\rho(\cdot)V$, with $\rho$ as in the second part of Lemma~\ref{lem:stinespring}, has the required properties. Conversely, by the first part of Lemma~\ref{lem:stinespring}, $\phi=V^*\rho(\cdot)V$, where $V$ is an isometry, since $V^*V=\phi(1)=I$, and $N_1=\rho(z)$, $N_2=\rho(w)$ are commuting unitaries with $A=CV^*N_1V$ and $B=CV^*N_2V$.
\end{proof}

\begin{lemma}\label{lem:finite}
Let $A,B\in\cB(\cH)$ and $C>0$. For a finite-dimensional subspace $\cF\subseteq\cH$, let $R_{\cF}\colon\cF\to\cH$ be the inclusion. Suppose $(R_{\cF}^*AR_{\cF},R_{\cF}^*BR_{\cF})\in\cD_C$ for every finite-dimensional subspace $\cF\subseteq\cH$. Then $(A,B)\in\cD_C$.
\end{lemma}

\begin{proof}
Let $\cF\subseteq\cH$ be a finite-dimensional subspace. By Lemma~\ref{lem:ucp}, there exists a unital completely positive map $\phi_{\cF}\colon C(\bT^2)\to\cB(\cF)$ with $\phi_{\cF}(z)=R_{\cF}^*AR_{\cF}/C$ and $\phi_{\cF}(w)=R_{\cF}^*BR_{\cF}/C$. Let $\tphi_{\cF}=R_{\cF}\phi_{\cF}(\cdot)R_{\cF}^*\colon C(\bT^2)\to\cB(\cH)$. It is completely positive, as the composition of $\phi_{\cF}$ with the completely positive map $T\mapsto R_{\cF}TR_{\cF}^*$, and $\|\tphi_{\cF}\|\le\|\phi_{\cF}\|=\|\phi_{\cF}(1)\|=1$. The finite-dimensional subspaces of $\cH$ form a directed set under inclusion, so $(\tphi_{\cF})_{\cF}$ is a net. By Lemma~\ref{lem:compact}, there exist a subnet $(\tphi_{\cF_\alpha})_{\alpha\in\Lambda}$ and a completely positive map $\phi\colon C(\bT^2)\to\cB(\cH)$ such that $\ip{x}{\tphi_{\cF_\alpha}(f)y}\to\ip{x}{\phi(f)y}$ for all $f\in C(\bT^2)$ and $x,y\in\cH$.

Let $x,y\in\cH$ and $\cF_0=\spn\{x,y\}$. Since $(\tphi_{\cF_\alpha})$ is a subnet, there is $\alpha_0\in\Lambda$ such that $\cF_\alpha\supseteq\cF_0$ for all $\alpha\ge\alpha_0$. For such $\alpha$, the vectors $x,y$ lie in $\cF_\alpha$. Since $R_{\cF_\alpha}^*$ is the orthogonal projection of $\cH$ onto $\cF_\alpha$ (see the beginning of this section), we get $R_{\cF_\alpha}^*x=x$ and $R_{\cF_\alpha}^*y=y$, and hence $\ip{x}{\tphi_{\cF_\alpha}(f)y}=\ip{x}{\phi_{\cF_\alpha}(f)y}$. Therefore, for all $\alpha\ge\alpha_0$,
\[
\ip{x}{\tphi_{\cF_\alpha}(1)y}=\ip xy,\qquad\ip{x}{\tphi_{\cF_\alpha}(z)y}=\tfrac1C\ip{x}{Ay},\qquad\ip{x}{\tphi_{\cF_\alpha}(w)y}=\tfrac1C\ip{x}{By}.
\]
Taking the limit in $\alpha$, we get $\ip{x}{\phi(1)y}=\ip xy$, $\ip{x}{\phi(z)y}=\frac1C\ip{x}{Ay}$ and $\ip{x}{\phi(w)y}=\frac1C\ip{x}{By}$. Since $x,y\in\cH$ are arbitrary, $\phi(1)=I$, $\phi(z)=A/C$ and $\phi(w)=B/C$. So $\phi$ is unital and completely positive, and hence, by Lemma~\ref{lem:ucp}, $(A,B)\in\cD_C$.
\end{proof}

The next lemma shows that the infimum defining $c(A,B)$ is attained.

\begin{lemma}\label{lem:attain}
Let $A,B\in\cB(\cH)$ and $C>0$. Then $(A,B)\in\cD_C$ if and only if $c(A,B)\le C$.
\end{lemma}

\begin{proof}
If $(A,B)\in\cD_C$, then $c(A,B)\le C$ by definition. Conversely, suppose $c(A,B)\le C$. For $k\in\bN$, we have $c(A,B)<C+\frac1k$, so $(A,B)\in\cD_{C'}$ for some $C'<C+\frac1k$, and hence $(A,B)\in\cD_{C+1/k}$ by monotonicity. So, by Lemma~\ref{lem:ucp}, there exists a unital completely positive map $\phi_k\colon C(\bT^2)\to\cB(\cH)$ with $\phi_k(z)=A/(C+\frac1k)$ and $\phi_k(w)=B/(C+\frac1k)$. Since $\|\phi_k\|=\|\phi_k(1)\|=1$, Lemma~\ref{lem:compact} gives a subnet $(\phi_{k_\alpha})_{\alpha\in\Lambda}$ and a completely positive map $\phi\colon C(\bT^2)\to\cB(\cH)$ such that $\ip{x}{\phi_{k_\alpha}(f)y}\to\ip{x}{\phi(f)y}$ for all $f\in C(\bT^2)$ and $x,y\in\cH$. Since $k_\alpha\to\infty$, we get $\phi(1)=I$, $\phi(z)=A/C$ and $\phi(w)=B/C$. So $\phi$ is unital and completely positive, and hence, by Lemma~\ref{lem:ucp}, $(A,B)\in\cD_C$.
\end{proof}

\begin{corollary}\label{cor:matrices}
Let $C>0$. If $(A,B)\in\cD_C$ for all $n\in\bN$ and all contractions $A,B\in\bM_n$, then $(A,B)\in\cD_C$ for all contractions $A,B$ on every Hilbert space. Moreover,
\[
C_2=\sup\bigl\{c(A,B):\ n\in\bN,\ A,B\in\bM_n\text{ contractions}\bigr\}.
\]
\end{corollary}

\begin{proof}
Let $A,B\in\cB(\cH)$ be contractions. For every finite-dimensional subspace $\cF\subseteq\cH$, the operators $R_{\cF}^*AR_{\cF}$ and $R_{\cF}^*BR_{\cF}$ are contractions on $\cF\cong\bC^{\dim\cF}$, so their pair lies in $\cD_C$ by hypothesis and Lemma~\ref{lem:compression}. Hence $(A,B)\in\cD_C$ by Lemma~\ref{lem:finite}. For the second statement, let $L$ be the supremum on the right, so that $1\le L\le C_2$, since $\|A\|\le C$ whenever $(A,B)\in\cD_C$. Every pair of contractions $A,B\in\bM_n$, $n\in\bN$, satisfies $c(A,B)\le L$, and hence lies in $\cD_L$ by Lemma~\ref{lem:attain}. By the first statement, all pairs of contractions lie in $\cD_L$, so $C_2\le L$.
\end{proof}

For a matrix or an operator $M$, we write $\Re M=\frac12(M+M^*)$ for its real part, $M\succeq0$ means that $M$ is positive semidefinite, and $M\preceq M'$ means $M'-M\succeq0$. The following lemma gives lower bounds for $c(A,B)$.

\begin{lemma}\label{lem:A1}
Let $A,B\in\bM_n$. Suppose $Y=Y^*\in\bM_n$ and $M_1,M_2\in\bM_n$ satisfy
\begin{equation}\label{eq:A1}
Y-\Re(\zeta M_1+\eta M_2)\succeq0\qquad\text{for all }(\zeta,\eta)\in\bT^2.
\end{equation}
If $\tr Y>0$, then $c(A,B)\ge\Re\bigl[\tr(M_1A)+\tr(M_2B)\bigr]/\tr Y$.
\end{lemma}

\begin{proof}
Transposing \eqref{eq:A1}, the triple $(Y^t,M_1^t,M_2^t)$ also satisfies \eqref{eq:A1}, since $\Re(\zeta M)^t=\Re(\zeta M^t)$ and a matrix and its transpose have the same eigenvalues. So, with $z,w$ the coordinate functions, $P=Y^t\otimes1-\Re(M_1^t\otimes z+M_2^t\otimes w)$ is a positive element of $\bM_n(C(\bT^2))$. Indeed, identifying $\bM_n(C(\bT^2))$ with $C(\bT^2,\bM_n)$, an element is positive if and only if its value at every point of $\bT^2$ is positive semidefinite, and the value of $P$ at $(\zeta,\eta)\in\bT^2$ is $Y^t-\Re(\zeta M_1^t+\eta M_2^t)=\bigl(Y-\Re(\zeta M_1+\eta M_2)\bigr)^t\succeq0$. Let $C>0$ with $A=CV^*N_1V$ and $B=CV^*N_2V$, and let $\rho$ be as in Lemma~\ref{lem:stinespring}, with $\rho(z)=N_1$ and $\rho(w)=N_2$. Since $\mathrm{id}_n\otimes\rho$ is a $*$-homomorphism, $(\mathrm{id}_n\otimes\rho)(P)=Y^t\otimes I-\Re(M_1^t\otimes N_1+M_2^t\otimes N_2)\succeq0$. Compressing by $I\otimes V$ gives
\[
Y^t\otimes I-\tfrac1C\Re\bigl(M_1^t\otimes A+M_2^t\otimes B\bigr)\succeq0.
\]
Let $\Omega=\sum_{k=0}^{n-1}e_k\otimes e_k\in\bC^n\otimes\bC^n$. For every $M\in\bM_n$,
\[
\ip{\Omega}{(M^t\otimes A)\Omega}=\sum_{j,k}\ip{e_j}{M^te_k}\ip{e_j}{Ae_k}=\sum_{j,k}M_{kj}A_{jk}=\tr(MA),
\]
and similarly with $B$ or $I$ in place of $A$. Since taking real parts commutes with evaluating at $\Omega$, the last inequality, evaluated at $\Omega$, gives $\tr Y-\frac1C\Re[\tr(M_1A)+\tr(M_2B)]\ge0$. By Lemma~\ref{lem:attain}, this holds for every $C>c(A,B)$, and letting $C\to c(A,B)$ gives the claim.
\end{proof}

For matrices, the lower bound of Lemma~\ref{lem:A1} is sharp.

\begin{proposition}\label{prop:sharp}
Let $A,B\in\bM_n$. Then
\[
c(A,B)=\max_{(Y,M_1,M_2)}\frac{\Re\bigl[\tr(M_1A)+\tr(M_2B)\bigr]}{\tr Y},
\]
where the maximum is taken over all triples $(Y,M_1,M_2)$ with ${\tr Y>0}$ satisfying \eqref{eq:A1}. In particular, $c(A,B)$ is attained at some such triple $(Y,M_1,M_2)$.
\end{proposition}

\begin{proof}
Denote by $\sigma$ the supremum of the right-hand side over all such triples; at the end of the proof, we show that it is attained. Note that $\sigma\ge0$, by taking $Y=I$ and $M_1=M_2=0$. By Lemma~\ref{lem:A1}, $c(A,B)\ge\sigma$. For the reverse inequality, we show that $(A,B)\in\cD_C$ for every $C>\sigma$. Since $c(A,B)$ is the infimum of all $C$ with $(A,B)\in\cD_C$, this gives $c(A,B)\le C$ for every $C>\sigma$, and hence $c(A,B)\le\sigma$. So fix $C>\sigma$, let $\cS=\spn\{1,z,\bar z,w,\bar w\}\subseteq C(\bT^2)$, and let $\phi_0\colon\cS\to\bM_n$ be the unital $*$-preserving linear map with $\phi_0(z)=A/C$ and $\phi_0(w)=B/C$. The self-adjoint elements of $\bM_n(\cS)$ are the elements $P=Y^t\otimes1-\Re(M_1^t\otimes z+M_2^t\otimes w)$ with $Y=Y^*$, and, as in the proof of Lemma~\ref{lem:A1}, $P$ is positive if and only if $(Y,M_1,M_2)$ satisfies \eqref{eq:A1}. In this case $Y\succeq0$, by \eqref{eq:A1} at $(\zeta,\eta)$ and $(-\zeta,-\eta)$. If $\tr Y>0$, then $\Re\bigl[\tr(M_1A)+\tr(M_2B)\bigr]/\tr Y\le\sigma<C$ by the definition of $\sigma$. If $\tr Y=0$, then $Y=0$, so the values of $P$ at $(\zeta,\eta)$ and $(-\zeta,-\eta)$ are negatives of each other and both positive semidefinite. Hence $P=0$, that is, $Y=M_1=M_2=0$, since $1,z,\bar z,w,\bar w$ are linearly independent. In both cases, $\Re\bigl[\tr(M_1A)+\tr(M_2B)\bigr]\le C\tr Y$. On the other hand, $(\mathrm{id}_n\otimes\phi_0)(P)=Y^t\otimes I-\frac1C\Re(M_1^t\otimes A+M_2^t\otimes B)$, so, with $\Omega$ as in the proof of Lemma~\ref{lem:A1},
\[
\ip{\Omega}{(\mathrm{id}_n\otimes\phi_0)(P)\Omega}=\tr Y-\tfrac1C\Re\bigl[\tr(M_1A)+\tr(M_2B)\bigr]\ge0.
\]
We show that $\phi_0$ is $n$-positive, that is, $(\mathrm{id}_n\otimes\phi_0)(P)\succeq0$ for every positive $P\in\bM_n(\cS)$. Let $P=[p_{ab}]\in\bM_n(\cS)$ be positive, let $v=\sum_{j,k}v_{jk}e_j\otimes e_k\in\bC^n\otimes\bC^n$, and define $T\in\bM_n$ by $Te_k=\sum_jv_{jk}e_j$, so that $v=(T\otimes I)\Omega$. Then $P'=T^*PT\in\bM_n(\cS)$ is again positive, since its value at each point of $\bT^2$ is $T^*$ times the value of $P$ times $T$. Moreover, $(T^*\otimes I)(\mathrm{id}_n\otimes\phi_0)(P)(T\otimes I)=(\mathrm{id}_n\otimes\phi_0)(P')$, since, by the linearity of $\phi_0$, the $(j,k)$ entry of both sides is $\sum_{a,b}\overline{T_{aj}}\,\phi_0(p_{ab})\,T_{bk}$. Hence, by the inequality above applied to $P'$,
\begin{align*}
\ip{v}{(\mathrm{id}_n\otimes\phi_0)(P)v}&=\ip{\Omega}{(T^*\otimes I)(\mathrm{id}_n\otimes\phi_0)(P)(T\otimes I)\Omega}\\
&=\ip{\Omega}{(\mathrm{id}_n\otimes\phi_0)(P')\Omega}\ge0.
\end{align*}
So $\phi_0$ is $n$-positive. Since $\phi_0$ takes values in $\bM_n$, it is completely positive \cite[Chapter~6]{Pau02}, and, by Arveson's extension theorem \cite[Chapter~7]{Pau02}, it extends to a unital completely positive map on $C(\bT^2)$. So $(A,B)\in\cD_C$ by Lemma~\ref{lem:ucp}.

It remains to show that the supremum $\sigma$ is attained. The quotient and \eqref{eq:A1} do not change when $(Y,M_1,M_2)$ is multiplied by a positive number, so we may restrict to the set of triples with $\tr Y=1$ satisfying \eqref{eq:A1}. This set contains $(\frac1nI,0,0)$. Let $(Y,M_1,M_2)$ be in this set. Then $Y\succeq0$, as shown above, so $\|Y\|\le\tr Y=1$. Averaging \eqref{eq:A1} over $\eta\in\bT$, and using it also at $-\zeta$, we get $-Y\preceq\Re(\zeta M_1)\preceq Y$ for every $\zeta\in\bT$. With $\zeta=1$ and $\zeta=-i$, this gives $\|\Re M_1\|\le1$ and $\|\Re(-iM_1)\|\le1$, and hence $\|M_1\|\le2$, since $M_1=\Re M_1+i\Re(-iM_1)$. Similarly, $\|M_2\|\le2$. So the set is closed and bounded in a finite-dimensional space, hence compact, and the continuous function $(Y,M_1,M_2)\mapsto\Re\bigl[\tr(M_1A)+\tr(M_2B)\bigr]$ attains its maximum $\sigma$ on it.
\end{proof}

For example, the maximum for the pairs $(X_2,Z_2)$ and $(J_2,F_1^*J_2F_1)$ is
attained at the triples used in Remark~\ref{rem:small} and in the proof of
Proposition~\ref{prop:gamma2}, respectively, where it is shown that
$c(X_2,Z_2)=\sqrt2$ and $c(J_2,F_1^*J_2F_1)=\frac{1+\sqrt2}2$.

We now introduce the Hilbert space on which our dilations act. Let $m\in\bN$. Denote by $\cL_m$ the space of all Borel functions $\xi\colon(-\pi,\pi]\to\bC^m$ with $\int_{-\pi}^{\pi}\|\xi(s)\|^2\,ds<\infty$, where functions which are equal almost everywhere are identified, equipped with the inner product
\[
\ip{\xi_1}{\xi_2}=\avg\ip{\xi_1(s)}{\xi_2(s)}\,ds.
\]
Then $\cL_m$ is a Hilbert space, namely $\cL_m=L^2\bigl((-\pi,\pi],\tfrac{ds}{2\pi}\bigr)\otimes\bC^m$. Integrals of vector-valued and matrix-valued functions are taken entrywise.

\begin{lemma}\label{lem:mult}
Let $B\colon(-\pi,\pi]\to\bM_m$ be a Borel function with $\sup_s\|B(s)\|<\infty$. Define $M_B\colon\cL_m\to\cL_m$ by $(M_B\xi)(s)=B(s)\xi(s)$. Then $M_B$ is bounded, $M_BM_{B'}=M_{BB'}$, $M_I=I$ and $M_B^*=M_{B^*}$, where $B^*(s)=B(s)^*$. In particular, if $B(s)$ is unitary for every $s$, then $M_B$ is unitary.
\end{lemma}

\begin{proof}
Since $\|B(s)\xi(s)\|\le\sup_t\|B(t)\|\,\|\xi(s)\|$, $M_B$ is bounded. The remaining assertions are clear, since products and adjoints act pointwise.
\end{proof}

The following function plays the central role in this article.

\begin{definition}[Half-angle function]\label{def:h}
Define $h\colon\bR\to\bC$ by
\begin{equation}\label{eq:h}
h(s)=(-1)^ke^{-is/2}\quad\text{for } s\in(-\pi+2\pi k,\pi+2\pi k],\ k\in\bZ.
\end{equation}
Since the intervals $(-\pi+2\pi k,\pi+2\pi k]$, $k\in\bZ$, are pairwise disjoint and cover $\bR$, the function $h$ is well defined. Moreover, $h$ is a Borel function with $|h(s)|=1$ for all $s\in\bR$, and $h$ is $2\pi$-periodic, whereas $s\mapsto e^{-is/2}$ is not.
\end{definition}

The following lemma computes the two averages of $h$ that we need.

\begin{lemma}\label{lem:averages}
The following hold:
\begin{enumerate}
\item[(a)] Let $g\colon\bR\to\bC$ be a bounded $2\pi$-periodic Borel function and $\psi\in\bR$. Then $\avg g(s-\psi)\,ds=\avg g(s)\,ds$.
\item[(b)] For every $\psi\in\bR$, we have
\begin{equation}\label{eq:averages}
\avg h(s-\psi)\,ds=\frac2\pi\qquad\text{and}\qquad \avg e^{is}h(s-\psi)\,ds=\frac2\pi e^{i\psi}.
\end{equation}
\end{enumerate}
\end{lemma}

\begin{proof}
(a) By the periodicity of $g$, the integral $\int_a^{a+2\pi}g(u)\,du$ does not depend on $a\in\bR$. Hence the substitution $u=s-\psi$ gives $\int_{-\pi}^{\pi}g(s-\psi)\,ds=\int_{-\pi-\psi}^{\pi-\psi}g(u)\,du=\int_{-\pi}^{\pi}g(u)\,du$.

(b) First let $\psi=0$. For $s\in(-\pi,\pi]$, we have $h(s)=e^{-is/2}$ by \eqref{eq:h} with $k=0$. Therefore,
\begin{align*}
\avg h(s)\,ds&=\frac{1}{2\pi}\Bigl[\frac{e^{-is/2}}{-i/2}\Bigr]_{-\pi}^{\pi}=\frac{2i}{2\pi}\bigl(e^{-i\pi/2}-e^{i\pi/2}\bigr)=\frac{2i}{2\pi}(-2i)=\frac2\pi,\\
\avg e^{is}h(s)\,ds&=\avg e^{is/2}\,ds=\frac{1}{2\pi}\Bigl[\frac{e^{is/2}}{i/2}\Bigr]_{-\pi}^{\pi}=\frac{-2i}{2\pi}(2i)=\frac2\pi.
\end{align*}
Now let $\psi\in\bR$. Since $h$ is bounded, Borel and $2\pi$-periodic (Definition~\ref{def:h}), the first identity in \eqref{eq:averages} follows from (a). For the second one, write $e^{is}h(s-\psi)=e^{i\psi}g(s-\psi)$ where $g(u)=e^{iu}h(u)$. Since $g$ is also bounded, Borel and $2\pi$-periodic, (a) gives $\avg e^{is}h(s-\psi)\,ds=e^{i\psi}\avg g(s)\,ds=\frac2\pi e^{i\psi}$.
\end{proof}

\section{A commuting dilation of the pair \texorpdfstring{$(A,AD)$}{(A,AD)}}\label{sec:dilation}

In this section, we prove that $C_2\le\pi/2$.

\begin{theorem}\label{thm:dilation}
Let $A\in\bM_m$ be unitary, $\psi_0,\dots,\psi_{m-1}\in\bR$ and $D=\diag(e^{i\psi_0},\dots,e^{i\psi_{m-1}})$. For $s\in(-\pi,\pi]$, let
\[
\Phi(s)=\diag\bigl(h(s-\psi_0),\dots,h(s-\psi_{m-1})\bigr)\quad\text{and}\quad G(s)=A\,\Phi(s).
\]
Let $N_1=M_G$ and $N_2=M_{e^{is}G}$ on $\cL_m$, and let $V\colon\bC^m\to\cL_m$ be defined by $(Vx)(s)=x$ for all $s$. Then $N_1,N_2$ are commuting unitaries, $V$ is an isometry, and
\begin{equation}\label{eq:dilation}
V^*N_1V=\frac2\pi A,\qquad V^*N_2V=\frac2\pi AD.
\end{equation}
In particular, $(A,AD)\in\cD_{\pi/2}$, and hence $c(A,AD)\le\pi/2$.
\end{theorem}

\begin{proof}
Since $|h|=1$, $\Phi(s)$ is a diagonal matrix with unimodular diagonal entries, and hence $\Phi(s)$, $G(s)=A\Phi(s)$ and $e^{is}G(s)$ are unitary for every $s$. Since the entries of $G(s)$ are bounded Borel functions of $s$, by Lemma~\ref{lem:mult}, $N_1$ and $N_2$ are unitaries. Moreover, $G(s)\cdot e^{is}G(s)=e^{is}G(s)^2=e^{is}G(s)\cdot G(s)$ for every $s$. This implies, by Lemma~\ref{lem:mult}, that $N_1N_2=M_{e^{is}G^2}=N_2N_1$.

Let $x,y\in\bC^m$ and $\xi\in\cL_m$. Then $\ip{Vx}{Vy}=\avg\ip{x}{y}\,ds=\ip{x}{y}$, so $V$ is an isometry, and $\ip{y}{V^*\xi}=\ip{Vy}{\xi}=\bigl\langle y,\avg\xi(s)\,ds\bigr\rangle$, so $V^*\xi=\avg\xi(s)\,ds$. Now we compute, using Lemma~\ref{lem:averages}(b) for each diagonal entry,
\begin{align*}
V^*N_1Vx&=\avg A\,\Phi(s)x\,ds=A\diag\Bigl(\avg h(s-\psi_k)\,ds\Bigr)_k x=\frac2\pi Ax,\\
V^*N_2Vx&=\avg e^{is}A\,\Phi(s)x\,ds=A\diag\Bigl(\avg e^{is}h(s-\psi_k)\,ds\Bigr)_k x\\
&=A\diag\Bigl(\frac2\pi e^{i\psi_k}\Bigr)_k x=\frac2\pi ADx.
\end{align*}
This proves \eqref{eq:dilation}, and multiplying by $\pi/2$ gives $(A,AD)\in\cD_{\pi/2}$.
\end{proof}

\begin{theorem}\label{thm:main}
Let $A,B\in\cB(\cH)$ be contractions on a Hilbert space $\cH$. Then $(A,B)\in\cD_{\pi/2}$. In particular, $c(A,B)\le\pi/2$, and hence $C_2\le\pi/2$.
\end{theorem}

\begin{proof}
By Corollary~\ref{cor:matrices}, it suffices to consider contractions $A,B\in\bM_m$. First, let $P,Q\in\bM_m$ be unitaries. Then $W=P^*Q$ is unitary, so by the spectral theorem there exist a unitary $R\in\bM_m$ and a diagonal unitary $D$ such that $W=RDR^*$. The matrix $A_0=R^*PR$ is unitary and, since $Q=PW$, we have $R^*QR=(R^*PR)(R^*WR)=A_0D$. By Theorem~\ref{thm:dilation}, $(A_0,A_0D)\in\cD_{\pi/2}$. Since $(P,Q)=(RA_0R^*,RA_0DR^*)$, Lemma~\ref{lem:compression} gives $(P,Q)\in\cD_{\pi/2}$.

Next, let $A,B\in\bM_m$ be contractions. By Lemma~\ref{lem:halmos}, $(A,B)$ is a compression of a pair $(U_A,U_B)$ of unitaries in $\bM_{2m}$. Since $(U_A,U_B)\in\cD_{\pi/2}$ by the first part, Lemma~\ref{lem:compression} gives $(A,B)\in\cD_{\pi/2}$.
\end{proof}

\begin{remark}\label{rem:C3}
Thompson's recursion \cite[Theorem~3.6]{Tho26} states that
\[
C_{d+1}\le\frac{d+1}{\sqrt{(1-p)\bigl(1+\sqrt{p^2-r^2}\bigr)}+d\,r\,C_d^{-1}}
\]
for $d\in\bN$ and $0<r\le p<1$. With $d=2$, Theorem~\ref{thm:main}, $p=0.8304$ and $r=0.8209$, this gives $C_3\le2.0243$, which slightly improves the bound $C_3\lesssim2.025$ of \cite[Corollary~3.7]{Tho26}.
\end{remark}

\section{Reduction to Jordan blocks}\label{sec:reduction}

In this section, we prove that $\gamma_n$ increases to $C_2$. We begin with a simple observation. Let $U\in\bM_n$ be unitary and $R=\begin{pmatrix}I_n\\0\end{pmatrix}\colon\bC^n\to\bC^{n+1}$. Since $J_n$ is the upper left $n\times n$ corner of both $X_{n+1}$ and $J_{n+1}$, and $\tU R=RU$, we have, for $T\in\{X_{n+1},J_{n+1}\}$,
\begin{equation}\label{eq:cyclic}
J_n=R^*TR\qquad\text{and}\qquad U^*J_nU=R^*\tU^*T\tU R.
\end{equation}
So $(J_n,U^*J_nU)$ is a compression of $(J_{n+1},\tU^*J_{n+1}\tU)$ and of the pair of unitaries $(X_{n+1},\tU^*X_{n+1}\tU)$. For $m\in\bN$, let $\widehat\gamma_m=\sup\{c(X_m,U^*X_mU):U\in\bM_m\text{ unitary}\}$. By Lemma~\ref{lem:compression}, and since all these pairs consist of contractions, we obtain
\begin{equation}\label{eq:gamma}
\gamma_n\le\gamma_{n+1}\le C_2\qquad\text{and}\qquad\gamma_n\le\widehat\gamma_{n+1}\le C_2\qquad(n\in\bN).
\end{equation}

The next lemma shows that admissible constants are stable under small perturbations.

\begin{lemma}\label{lem:perturb}
Let $A,B,A',B'\in\bM_m$, $C>0$ and $(A',B')\in\cD_C$. Let $\varepsilon=\max\{\|A-A'\|,\|B-B'\|\}$. Then $(A,B)\in\cD_{C+2\varepsilon}$. In particular, $c(A,B)\le c(A',B')+2\varepsilon$.
\end{lemma}

\begin{proof}
First, let $\Delta_1,\Delta_2\in\bM_m$ with $\|\Delta_1\|,\|\Delta_2\|\le\frac12$, and let $U_\pm\in\bM_{2m}$ be the unitary dilations of the contractions $\Delta_1\pm\Delta_2$ given by Lemma~\ref{lem:halmos}. Then $N_1=U_+\oplus U_-$ and $N_2=U_+\oplus(-U_-)$ are commuting unitaries, and $Vx=\frac1{\sqrt2}(V_0x,V_0x)$ is an isometry with $V^*N_1V=\Delta_1$ and $V^*N_2V=\Delta_2$. So $(\Delta_1,\Delta_2)\in\cD_1$.

Now let $\varepsilon>0$ (the case $\varepsilon=0$ is trivial) and $C'=C+2\varepsilon$. By scaling, $\frac{C'}{C}(A',B')\in\cD_{C'}$ and, by the first part, $\frac{C'}{2\varepsilon}(A-A',B-B')\in\cD_{C'}$. Since
\[
(A,B)=\frac{C}{C'}\cdot\frac{C'}{C}(A',B')+\frac{2\varepsilon}{C'}\cdot\frac{C'}{2\varepsilon}(A-A',B-B'),
\]
Lemma~\ref{lem:convex} gives $(A,B)\in\cD_{C'}$ and $c(A,B)\le c(A',B')+2\varepsilon$.
\end{proof}

Let $\{\delta_k\}_{k\ge0}$ be the standard orthonormal basis of $\ell^2(\bN_0)$, where $\bN_0=\{0,1,2,\dots\}$, and let $S$ be the backward shift, that is, $S\delta_k=\delta_{k-1}$ for $k\ge1$ and $S\delta_0=0$. The next lemma shows that every strict contraction is approximately a compression of $J_N\otimes I$.

\begin{lemma}\label{lem:approx}
Let $A\in\bM_n$ with $\|A\|<1$. Then there exist isometries $\widetilde V_N\colon\bC^n\to\bC^N\otimes\bC^n$ such that $\|\widetilde V_N^*(J_N\otimes I_n)\widetilde V_N-A\|\to0$ as $N\to\infty$.
\end{lemma}

\begin{proof}
Let $D_A=(I-A^*A)^{1/2}$, and define $V\colon\bC^n\to\ell^2(\bN_0)\otimes\bC^n$ by $Vx=\sum_{k\ge0}\delta_k\otimes D_AA^kx$. Since $\|D_AA^kx\|^2=\|A^kx\|^2-\|A^{k+1}x\|^2$ and $A^kx\to0$, the series converges and $V$ is an isometry. Moreover, $(S\otimes I)V=VA$, so $V^*(S\otimes I)V=A$. Let $P_N$ be the orthogonal projection onto $\spn\{\delta_0,\dots,\delta_{N-1}\}\cong\bC^N$, so that $P_NSP_N=J_N$, and let $V_N=(P_N\otimes I)V$. Then $\|V-V_N\|\le\|A\|^N\to0$, and $G_N=V_N^*V_N=I-A^{*N}A^N$ is invertible with $G_N\to I$. Hence $\widetilde V_N=V_NG_N^{-1/2}$ is an isometry. Since $(P_N\otimes I)V\to V$, we get
\[
V_N^*(J_N\otimes I)V_N=V^*(P_N\otimes I)(S\otimes I)(P_N\otimes I)V\to V^*(S\otimes I)V=A,
\]
and therefore $\widetilde V_N^*(J_N\otimes I)\widetilde V_N=G_N^{-1/2}V_N^*(J_N\otimes I)V_NG_N^{-1/2}\to A$.
\end{proof}

The next lemma shows that $J_N\otimes I_n$, together with all its unitary conjugates, sits inside a single Jordan block.

\begin{lemma}\label{lem:embed}
Let $N,n\in\bN$, $M=(N+1)n$, $\cE_N=\bC^N\otimes\bC^n$ and $T_N=J_N\otimes I_n$. Then there is an isometry $\iota\colon \cE_N\to\bC^M$ such that $\iota^*J_M\iota=T_N$. Moreover, for every unitary $\Gamma\in\cB(\cE_N)$, there is a unitary $\widetilde\Gamma\in\bM_M$ such that $\iota^*\widetilde\Gamma^*J_M\widetilde\Gamma\iota=\Gamma^*T_N\Gamma$.
\end{lemma}

\begin{proof}
Let $\{f_0,\dots,f_{M-1}\}$, $\{\delta_0,\dots,\delta_{N-1}\}$ and $\{e_0,\dots,e_{n-1}\}$ be the standard bases of $\bC^M$, $\bC^N$ and $\bC^n$, respectively. Define $\iota(\delta_k\otimes e_l)=f_{l(N+1)+k}$ for $0\le k\le N-1$ and $0\le l\le n-1$. Then $\iota$ is an isometry, and its range is spanned by the vectors $f_j$ with $j\not\equiv N\pmod{N+1}$. For $k\ge1$, we have $J_M\iota(\delta_k\otimes e_l)=f_{l(N+1)+k-1}=\iota(\delta_{k-1}\otimes e_l)=\iota T_N(\delta_k\otimes e_l)$. For $k=0$, $J_M\iota(\delta_0\otimes e_l)$ is either $0$ (if $l=0$) or $f_{l(N+1)-1}$, whose index is $\equiv N\pmod{N+1}$. In both cases it is orthogonal to the range of $\iota$, and $T_N(\delta_0\otimes e_l)=0$. Therefore, $\iota^*J_M\iota=T_N$. Now let $\Gamma\in\cB(\cE_N)$ be unitary and $\widetilde\Gamma=\iota\Gamma\iota^*+(I-\iota\iota^*)$. Then $\widetilde\Gamma$ is unitary and $\widetilde\Gamma\iota=\iota\Gamma$. Therefore, $\iota^*\widetilde\Gamma^*J_M\widetilde\Gamma\iota=\Gamma^*\iota^*J_M\iota\Gamma=\Gamma^*T_N\Gamma$.
\end{proof}
\begin{theorem}\label{thm:limit}
The sequence $(\gamma_n)$ is nondecreasing and converges to $C_2$. In particular, $\sup_n\gamma_n=C_2$.
\end{theorem}

\begin{proof}
By \eqref{eq:gamma}, $(\gamma_n)$ is nondecreasing and $L=\lim_n\gamma_n=\sup_n\gamma_n\le C_2$. By Corollary~\ref{cor:matrices}, it remains to show that $c(A,B)\le L$ for all $n\in\bN$ and all contractions $A,B\in\bM_n$.

First, let $A,B\in\bM_n$ with $\|A\|,\|B\|<1$. By Lemma~\ref{lem:approx}, there are isometries $\widetilde V_N,\widetilde V_N'\colon\bC^n\to \cE_N=\bC^N\otimes\bC^n$ such that $A_N=\widetilde V_N^*T_N\widetilde V_N\to A$ and $B_N=\widetilde V_N'^*T_N\widetilde V_N'\to B$, where $T_N=J_N\otimes I_n$. Since $\cE_N$ is finite-dimensional, there is a unitary $\Gamma\in\cB(\cE_N)$ with $\Gamma \widetilde V_N=\widetilde V_N'$, and then $B_N=\widetilde V_N^*\Gamma^*T_N\Gamma \widetilde V_N$. By Lemma~\ref{lem:embed}, with $M=(N+1)n$, the pair $(A_N,B_N)$ is the compression of $(J_M,\widetilde\Gamma^*J_M\widetilde\Gamma)$ by $\iota \widetilde V_N$. So $c(A_N,B_N)\le\gamma_M\le L$ by Lemma~\ref{lem:compression}, and Lemma~\ref{lem:perturb} gives $c(A,B)\le L+2\max\{\|A-A_N\|,\|B-B_N\|\}$ for every $N$. Letting $N\to\infty$, we get $c(A,B)\le L$.

Next, if $A,B\in\bM_n$ are contractions, then $c(rA,rB)\le L$ for $0<r<1$, so $c(A,B)\le L/r$ by scaling, and letting $r\to1$ gives $c(A,B)\le L$.
\end{proof}

\section{Variants of the averaging method}\label{sec:variants}

In this section, we discuss variants of the averaging method of Section~\ref{sec:dilation} and its limitations. The construction of Theorem~\ref{thm:dilation} is a special case of the following one. Its proof is the same as that of Theorem~\ref{thm:dilation}, with the average $\avg\cdot\,ds$ replaced by the integral with respect to $\nu$.

\begin{proposition}\label{prop:flexible}
Let $A\in\bM_m$ be unitary, $\psi_0,\dots,\psi_{m-1}\in\bR$ and $D=\diag(e^{i\psi_0},\dots,e^{i\psi_{m-1}})$. Let $\nu$ be a Borel probability measure on $(-\pi,\pi]$ and $\kappa>0$. Suppose $g_0,\dots,g_{m-1}$ are Borel functions on $(-\pi,\pi]$ such that $|g_k|=1$ $\nu$-almost everywhere and
\begin{equation}\label{eq:flexible}
\int g_k\,d\nu=\kappa,\qquad\int e^{is}g_k(s)\,d\nu(s)=\kappa\,e^{i\psi_k}\qquad(0\le k\le m-1).
\end{equation}
Then $(A,AD)\in\cD_{1/\kappa}$.
\end{proposition}

Theorem~\ref{thm:dilation} is the case $d\nu=\frac{ds}{2\pi}$, $g_k(s)=h(s-\psi_k)$ and $\kappa=2/\pi$. Example~\ref{ex:pm1} and Proposition~\ref{prop:finite} are discrete cases with the same functions $g_k(s)=h(s-\psi_k)$, in which $\nu$ is adapted to the spectrum of $D$ and gives a better constant.

\begin{example}\label{ex:pm1}
Let $p\in\bN$, let $A\in\bM_m$ be unitary, and let $D=\diag(e^{i\psi_k})_k$ be a diagonal unitary with $D^p=I$, that is, $\psi_k\in\frac{2\pi}{p}\bZ$. Let $s_j=(2j-p+1)\pi/p$ for $0\le j\le p-1$, let $\nu$ be the probability measure with $\nu(\{s_j\})=\frac1p$ for all $j$, and let $g_k(s)=h(s-\psi_k)$. The points $s_j$ lie in $(-\pi,\pi)$ and form a coset of $\frac{2\pi}{p}\bZ$ modulo $2\pi$. Since $\psi_k\in\frac{2\pi}{p}\bZ$, the points $s_j-\psi_k$ are the points $s_j$ modulo $2\pi$, in a different order. Since $h$ and $u\mapsto e^{iu}h(u)$ are $2\pi$-periodic, and $h(s_j)=e^{-is_j/2}$, we get
\begin{gather*}
\sum_jh(s_j-\psi_k)=\sum_jh(s_j)=\sum_je^{-is_j/2},\\
\sum_je^{is_j}h(s_j-\psi_k)=e^{i\psi_k}\sum_je^{is_j}h(s_j)=e^{i\psi_k}\sum_je^{is_j/2}.
\end{gather*}
Since $s_{p-1-j}=-s_j$, replacing $j$ by $p-1-j$ shows that $\sum_je^{-is_j/2}=\sum_je^{is_j/2}$, and summing the geometric progression gives
\[
\sum_je^{is_j/2}=e^{-i\frac{(p-1)\pi}{2p}}\,\frac{1-e^{i\pi}}{1-e^{i\pi/p}}=\frac1{\sin\frac{\pi}{2p}},
\]
since $1-e^{i\pi/p}=-2i\sin\frac{\pi}{2p}\,e^{i\pi/(2p)}$. Hence $\int g_k\,d\nu=\kappa_p$ and $\int e^{is}g_k(s)\,d\nu(s)=\kappa_pe^{i\psi_k}$, where $\kappa_p=1/(p\sin\frac{\pi}{2p})$. So, by Proposition~\ref{prop:flexible}, $(A,AD)\in\cD_C$ with $C=p\sin(\pi/(2p))$. As in the first part of the proof of Theorem~\ref{thm:main}, and since $(P,Q)\in\cD_C$ if and only if $(P,\zeta Q)\in\cD_C$ for $\zeta\in\bT$, it follows that every pair of unitaries $(P,Q)$ with $(P^*Q)^p\in\bC I$ satisfies $c(P,Q)\le p\sin(\pi/(2p))$.
\end{example}

Example~\ref{ex:pm1} extends to every pair of unitaries $(P,Q)$ for which $P^*Q$ has finite spectrum. For $m\in\bN$, let $\lambda_m=m\sin(\pi/(2m))$.

\begin{proposition}\label{prop:finite}
Let $P,Q\in\cB(\cH)$ be unitaries such that the spectrum of $P^*Q$ has at most $m$ points. Then $(P,Q)\in\cD_{\lambda_m}$. Consequently, $c(A,B)\le\lambda_n$ for all contractions $A,B\in\bM_n$; in particular, $\gamma_n\le\lambda_n$.
\end{proposition}

\begin{proof}
Let $e^{i\psi_1},\dots,e^{i\psi_r}$, with $r\le m$, be the distinct points of the spectrum of $W=P^*Q$, labelled so that $\psi_1<\psi_2<\dots<\psi_r<\psi_1+2\pi$, and let $E_1,\dots,E_r$ be the corresponding spectral projections, so that $W=\sum_ke^{i\psi_k}E_k$. Put $\psi_{r+1}=\psi_1+2\pi$, $\tau_l=\psi_{l+1}-\psi_l$ and $a_l=e^{i\psi_l/2}$ for $1\le l\le r+1$; thus $\sum_l\tau_l=2\pi$ and $a_{r+1}=-a_1$. Let $\Theta=\sum_ka_kE_k$, a unitary with $\Theta^2=W$, and let $R_l=I-2(E_1+\dots+E_l)$ for $1\le l\le r$, a self-adjoint unitary. Fix $k\in\{1,\dots,r\}$ and $x\in E_k\cH$. Since the $E_j$ are mutually orthogonal projections, $(E_1+\dots+E_l)x=x$ if $l\ge k$ and $(E_1+\dots+E_l)x=0$ if $l<k$; hence $R_lx=x$ for $l<k$ and $R_lx=-x$ for $l\ge k$. Both sums below telescope, so, since $a_{r+1}=-a_1$,
\begin{align*}
\sum_{l=1}^r(a_{l+1}-a_l)R_lx&=\Bigl(\sum_{l=1}^{k-1}(a_{l+1}-a_l)-\sum_{l=k}^{r}(a_{l+1}-a_l)\Bigr)x\\
&=\bigl((a_k-a_1)-(a_{r+1}-a_k)\bigr)x=2a_kx=2\Theta x.
\end{align*}
Since $E_1+\dots+E_r=I$, the subspaces $E_k\cH$ span $\cH$, and hence
\begin{equation}\label{eq:telescope}
\sum_{l=1}^r(a_{l+1}-a_l)R_l=2\Theta.
\end{equation}
Since $|a_{l+1}-a_l|=2\sin\frac{\tau_l}4$, we have $a_{l+1}-a_l=2\sin\frac{\tau_l}4\,\omega_l$ for some $\omega_l\in\bT$. Let $C=\sum_l\sin\frac{\tau_l}4$ and $t_l=C^{-1}\sin\frac{\tau_l}4$, so that $t_l\ge0$ and $\sum_lt_l=1$. By \eqref{eq:telescope}, $\Theta=C\sum_lt_l\omega_lR_l$ and $\Theta^*=C\sum_lt_l\bar\omega_lR_l$. Therefore the unitaries $T_l=P\Theta R_l$ satisfy
\[
P=P\Theta\Theta^*=C\sum_lt_l\bar\omega_lT_l,\qquad Q=P\Theta^2=C\sum_lt_l\omega_lT_l.
\]
Let $\cK=\cH\oplus\dots\oplus\cH$ ($r$ copies), $Vx=(\sqrt{t_1}\,x,\dots,\sqrt{t_r}\,x)$, $N_1=\bigoplus_l\bar\omega_lT_l$ and $N_2=\bigoplus_l\omega_lT_l$. Then $V\colon\cH\to\cK$ is an isometry, $N_1$ and $N_2$ are unitaries which commute, and $CV^*N_1V=P$, $CV^*N_2V=Q$. So $(P,Q)\in\cD_C$. Finally, $\sum_l\frac{\tau_l}4=\frac\pi2$, so the concavity of $\sin$ on $[0,\frac\pi2]$ gives $C\le r\sin\frac{\pi}{2r}=\lambda_r\le\lambda_m$, and hence $(P,Q)\in\cD_{\lambda_m}$ by monotonicity.

Now let $A,B\in\bM_n$ be contractions. By the Russo--Dye theorem \cite{RD66}, $A=\frac12(U_1+U_1')$ and $B=\frac12(U_2+U_2')$ with unitaries $U_1,U_1',U_2,U_2'\in\bM_n$; indeed, if $A=U_0|A|$ with $U_0$ unitary and $H=\arccos|A|$, then $A=\frac12(U_0e^{iH}+U_0e^{-iH})$. Since $U_1^*U_2$ and $U_1'^*U_2'$ have at most $n$ eigenvalues, both pairs lie in $\cD_{\lambda_n}$, and hence so does $(A,B)$, by Lemma~\ref{lem:convex}.
\end{proof}

\begin{remark}\label{rem:small}
Proposition~\ref{prop:finite} gives $\lambda_2=\sqrt2$, $\lambda_3=1.5$ and $\lambda_4=4\sin(\pi/8)\approx1.5307$, and $\lambda_m$ increases to $\pi/2$ as $m\to\infty$. In particular, $c(A,B)\le\sqrt2$ for all contractions $A,B\in\bM_2$, and this bound is attained at $(X_2,Z_2)$, where $X_2=\bigl(\begin{smallmatrix}0&1\\1&0\end{smallmatrix}\bigr)$ and $Z_2=\diag(1,-1)$ by \eqref{eq:JX} and \eqref{eq:Z}. Indeed, $X_2$ and $Z_2$ are anticommuting self-adjoint unitaries, so $\bigl(\Re(\zeta X_2+\eta Z_2)\bigr)^2=\bigl((\Re\zeta)^2+(\Re\eta)^2\bigr)I\preceq2I$ for $(\zeta,\eta)\in\bT^2$. Hence $Y=\sqrt2\,I$, $M_1=X_2$ and $M_2=Z_2$ satisfy \eqref{eq:A1}, and since $\tr Y=2\sqrt2$ and $\tr(M_1X_2)+\tr(M_2Z_2)=4$, Lemma~\ref{lem:A1} gives $c(X_2,Z_2)\ge\sqrt2$. Moreover, by Proposition~\ref{prop:lower}, $c(A,B)\le\lambda_3<4/\varphi^2\le C_2$ for all contractions $A,B\in\bM_3$, and, numerically, $c(A,B)\le\lambda_4<c_{\theta_s}\le C_2$ for all contractions $A,B\in\bM_4$. Thus $C_2$ cannot be approached by pairs of matrices of size at most $3$, and numerically of size at most $4$.
\end{remark}

The proof of Proposition~\ref{prop:finite} is an instance of the averaging in Theorem~\ref{thm:dilation}. Let $s_l=\frac{\psi_l+\psi_{l+1}}2+\pi$ and $\Phi(s)=\sum_kh(s-\psi_k)E_k$. Since $a_{l+1}-a_l=2\sin\frac{\tau_l}4\,e^{is_l/2}$, we have $\omega_l=e^{is_l/2}$. Moreover, $s_l-\psi_k\in(-\pi,\pi)$ if $k>l$ and $s_l-\psi_k\in(\pi,3\pi)$ if $k\le l$, so $\bar\omega_l\Theta R_l=\Phi(s_l)$. Hence the $l$-th pair in the proof is $(\bar\omega_lT_l,\omega_lT_l)=(P\Phi(s_l),e^{is_l}P\Phi(s_l))$, which, for matrices and up to unitary equivalence, is the pair $(G(s),e^{is}G(s))$ of Theorem~\ref{thm:dilation} at $s=s_l$. Thus Theorem~\ref{thm:dilation} averages these pairs with respect to $\frac{ds}{2\pi}$, while Proposition~\ref{prop:finite} uses the measure $\nu$ with $\nu(\{s_l\})=t_l$, with one point opposite the middle of each gap of the spectrum. If the points $e^{i\psi_k}$ are all the $p$-th roots of unity, this is the measure of Example~\ref{ex:pm1}, and as the spectrum fills the circle, these measures approach $\frac{ds}{2\pi}$ and $\sum_l\sin\frac{\tau_l}4\to\frac\pi2$.

However, the following proposition shows that the constant $\pi/2$ of Theorem~\ref{thm:dilation} is optimal for the method of Proposition~\ref{prop:flexible} whenever the phases $\psi_k$ are dense in the circle.

\begin{proposition}\label{prop:optimal}
Let $\nu$ be a Borel probability measure on $(-\pi,\pi]$, $\kappa>0$ and $\psi\in\bR$. Suppose $g$ is a Borel function on $(-\pi,\pi]$ with $|g|\le1$ $\nu$-almost everywhere such that $\int g\,d\nu=\kappa$ and $\int e^{is}g(s)\,d\nu(s)=\kappa e^{i\psi}$. Then
\begin{equation}\label{eq:optimal}
2\kappa\le\int\bigl|1+e^{i(s-\psi)}\bigr|\,d\nu(s).
\end{equation}
Consequently, if for a fixed $\nu$ and $\kappa$ such a function $g=g_\psi$ exists for every $\psi$ in a dense subset of $\bR$, then $\kappa\le2/\pi$.
\end{proposition}

\begin{proof}
We compute
\[
2\kappa=\kappa+e^{-i\psi}\kappa e^{i\psi}=\int\bigl(1+e^{i(s-\psi)}\bigr)g(s)\,d\nu(s)\le\int\bigl|1+e^{i(s-\psi)}\bigr|\,d\nu(s),
\]
since $|g|\le1$. This proves \eqref{eq:optimal}. Now suppose \eqref{eq:optimal} holds for every $\psi$ in a dense subset of $\bR$. Since the integrand is bounded by $2$ and continuous in $\psi$, by the dominated convergence theorem the right-hand side of \eqref{eq:optimal} is continuous in $\psi$, and hence \eqref{eq:optimal} holds for every $\psi\in\bR$. Averaging over $\psi\in(-\pi,\pi]$ and using Fubini's theorem and Lemma~\ref{lem:averages}(a), we obtain
\begin{align*}
2\kappa&\le\int\Bigl(\avg\bigl|1+e^{i(s-\psi)}\bigr|\,d\psi\Bigr)d\nu(s)\\
&=\avg\bigl|1+e^{iu}\bigr|\,du=\avg2\Bigl|\cos\frac u2\Bigr|\,du=\frac4\pi.
\end{align*}
Therefore, $\kappa\le2/\pi$.
\end{proof}

\section{Diagonal and Fourier unitaries}\label{sec:special}

In this section, we study the pairs $(J_n,U^*J_nU)$ for two special types of unitaries $U$, and we report some numerical observations. By Proposition~\ref{prop:lower}, the best known lower bound for $C_2$ comes from pairs of $e^{i\theta}$-commuting unitaries. Both types of $U$ make $(J_n,U^*J_nU)$ close to such a pair.

The first type consists of the diagonal unitaries. For every $\theta\in\bR$, there is a diagonal unitary $U$ such that $(J_n,U^*J_nU)$ is a compression of a pair of $e^{i\theta}$-commuting unitaries (Proposition~\ref{prop:qcomm}).

The second type consists of the Fourier matrices $F_p$ defined below. The pair $(J_n,F_p^*J_nF_p)$ is close to the pair $(X_n,Z_n^p)$, which satisfies $X_nZ_n^p=e^{2\pi ip/n}Z_n^pX_n$. In fact, $J_n$ and $X_n$ differ by a matrix of rank one, and so do $F_p^*J_nF_p$ and $Z_n^p$ (Proposition~\ref{prop:fourier}).

Both types also occur for small $n$: $\gamma_2$ is attained at a Fourier matrix (Proposition~\ref{prop:gamma2}), whereas a diagonal unitary gives $\gamma_3\ge\sqrt2$, and numerically $\gamma_3=\sqrt2$ (see the discussion after Proposition~\ref{prop:gamma2}).

\begin{proposition}\label{prop:gamma2}
Let $F_1=\frac1{\sqrt2}\begin{pmatrix}1&1\\1&-1\end{pmatrix}$. Then $\gamma_2=c(J_2,F_1^*J_2F_1)=\frac{1+\sqrt2}2$, whereas $c(J_2,U^*J_2U)=1$ for every diagonal unitary $U\in\bM_2$.
\end{proposition}

\begin{proof}
Write $X=X_2$ and $Z=Z_2$, see \eqref{eq:JX} and \eqref{eq:Z}, and $K=XZ$. Since $XZ=-ZX$, we have $K^2=-I$, $K^*=-K$ and $J_2=\frac12(X-K)$.

Let $U\in\bM_2$ be unitary, $x=U^*e_0$ and $y=U^*e_1$, so that $U^*J_2U=xy^*$. There is a diagonal unitary $D$ such that $D^*x=x_t:=(\cos t,\sin t)$ for some $t\in[0,\frac\pi2]$, and then $D^*y=\eta y_t$ with $y_t=(-\sin t,\cos t)$ and $\eta\in\bT$. Hence $(D^*J_2D,D^*U^*J_2UD)=(\zeta J_2,\bar\eta x_ty_t^*)$ for some $\zeta\in\bT$. Since $(A,B)\in\cD_C$ if and only if $(\zeta A,\eta B)\in\cD_C$ for $\zeta,\eta\in\bT$, Lemma~\ref{lem:compression} gives $c(J_2,U^*J_2U)=c(J_2,x_ty_t^*)$. Let $Q_t=x_ty_t^*+y_tx_t^*$, a self-adjoint unitary. Since $x_ty_t^*-y_tx_t^*=-K$, we have $x_ty_t^*=\frac12(Q_t-K)$, and hence
\[
(J_2,x_ty_t^*)=\tfrac12(X,Q_t)+\tfrac12(-K,-K).
\]
Here $(-K,-K)\in\cD_1$, and $(X,Q_t)\in\cD_{\sqrt2}$ by Proposition~\ref{prop:finite}. By scaling and Lemma~\ref{lem:convex}, $(J_2,x_ty_t^*)\in\cD_{(1+\sqrt2)/2}$. Thus $\gamma_2\le\frac{1+\sqrt2}2$.

Next, $F_1^*XF_1=Z$ and $F_1^*ZF_1=X$, so $F_1^*KF_1=ZX=-K$ and $B=F_1^*J_2F_1=\frac12(Z+K)$. Let $Y=2I$, $M_1=\sqrt2X+K$ and $M_2=\sqrt2Z-K$. Let $(\zeta,\eta)\in\bT^2$. Since $K^*=-K$, we have $\Re(\zeta K)=i(\Im\zeta)K$ and $\Re(\eta K)=i(\Im\eta)K$, so
\[
\Re(\zeta M_1+\eta M_2)=\sqrt2(\Re\zeta)X+\sqrt2(\Re\eta)Z+(\Im\zeta-\Im\eta)\,iK.
\]
The self-adjoint unitaries $X$, $Z$ and $iK$ anticommute pairwise, so the square of this matrix is $\bigl(2(\Re\zeta)^2+2(\Re\eta)^2+(\Im\zeta-\Im\eta)^2\bigr)I=\bigl(4-(\Im\zeta+\Im\eta)^2\bigr)I\preceq4I$. Hence \eqref{eq:A1} holds. Moreover, $XK=Z$, $KX=-Z$, $ZK=-X$ and $KZ=X$ are traceless, so $\tr(M_1J_2)=\frac12\tr(\sqrt2I+I)=\sqrt2+1$ and, similarly, $\tr(M_2B)=\sqrt2+1$, while $\tr Y=4$. By Lemma~\ref{lem:A1}, $c(J_2,B)\ge\frac{1+\sqrt2}2$.

Finally, if $U$ is diagonal, then $U^*J_2U=\zeta J_2$ with $\zeta\in\bT$. So $c(J_2,U^*J_2U)=1$.
\end{proof}

For $n=3$, the diagonal unitary $U=\diag(1,1,-1)$ gives $c(J_3,U^*J_3U)\ge\sqrt2$. Indeed, $Y=\diag(1,2,1)$, $M_1=\sqrt2J_3^*$ and $M_2=\sqrt2U^*J_3^*U$ satisfy \eqref{eq:A1}, since, for $(\zeta,\eta)\in\bT^2$, $Y-\Re(\zeta M_1+\eta M_2)$ is tridiagonal with diagonal $(1,2,1)$ and off-diagonal entries of moduli $|\zeta+\eta|/\sqrt2$ and $|\zeta-\eta|/\sqrt2$, so that its principal minors are nonnegative and its determinant is $2-\frac12(|\zeta+\eta|^2+|\zeta-\eta|^2)=0$. Moreover, $\tr Y=4$ and $\tr(M_1J_3)=\tr(M_2U^*J_3U)=2\sqrt2$, so Lemma~\ref{lem:A1} applies. Together with Proposition~\ref{prop:finite}, $\sqrt2\le\gamma_3\le\frac32$. Moreover, the numerical search of Remark~\ref{rem:numerics}, which computes $c(J_3,U^*J_3U)$ as the maximum in Proposition~\ref{prop:sharp} and then maximizes over unitaries $U\in\bM_3$, found no value above $\sqrt2$. For $n=5$, the Fourier matrix $F_2$ defined below gives a larger computed value than all diagonal unitaries we found (Remark~\ref{rem:numerics}).

For $n\in\bN$ and $\beta=(\beta_1,\dots,\beta_{n-1})\in\bR^{n-1}$, let $B_\beta\in\bM_n$ be defined by $B_\beta e_k=e^{i\beta_k}e_{k-1}$ for $1\le k\le n-1$ and $B_\beta e_0=0$. Let $D=\diag(e^{i\psi_0},\dots,e^{i\psi_{n-1}})$ with $\psi_0=0$ and $\psi_k-\psi_{k-1}=\beta_k$. Then $D^*J_nD=B_\beta$. Thus the pairs $(J_n,B_\beta)$ are exactly the pairs $(J_n,U^*J_nU)$ with $U$ diagonal. Recall from Section~\ref{sec:reduction} that $\{\delta_k\}_{k\ge0}$ is the standard orthonormal basis of $\ell^2(\bN_0)$ and $S$ is the backward shift. If $\widehat D$ is a diagonal unitary on $\ell^2(\bN_0)$ whose first $n$ diagonal entries are those of $D$, then $(J_n,B_\beta)$ is the compression of $(S,\widehat D^*S\widehat D)$ to $\spn\{\delta_0,\dots,\delta_{n-1}\}$. If $\beta_k=-k\theta$ for all $k$, then $B_\beta J_n=e^{i\theta}J_nB_\beta$, and $(J_n,B_\beta)$ is a compression of a pair of $e^{i\theta}$-commuting unitaries, namely of the bilateral shift $u$ and the weighted shift $v$ on $\ell^2(\bZ)$ given by $u\delta_k=\delta_{k-1}$ and $v\delta_k=e^{-ik\theta}\delta_{k-1}$, where $\{\delta_k\}_{k\in\bZ}$ is the standard orthonormal basis of $\ell^2(\bZ)$; then $vu=e^{i\theta}uv$.

\begin{proposition}\label{prop:qcomm}
Let $\theta\in\bR$ and $\beta_k=-k\theta$ for $1\le k\le n-1$. Then $\cos(\pi/(n+1))\,c_\theta\le c(J_n,B_\beta)\le c_\theta$. In particular, $\gamma_n\ge\cos(\pi/(n+1))\,c^\star$ for every $n\in\bN$.
\end{proposition}

\begin{proof}
By the definition of $c_\theta$, $c(a,b)\le c_\theta$ for every pair $(a,b)$ of $e^{i\theta}$-commuting unitaries. Since $(J_n,B_\beta)$ is a compression of the pair $(u,v)$ above, Lemma~\ref{lem:compression} gives $c(J_n,B_\beta)\le c_\theta$.

For the lower bound, we use \eqref{eq:ctheta}. By the universal property of $(u_\theta,v_\theta)$ (Section~\ref{sec:prelim}), every pair $(a,b)$ of $e^{i\theta}$-commuting unitaries is the image of $(u_\theta,v_\theta)$ under a unital $*$-homomorphism, and $*$-homomorphisms are contractive, so $\|a+a^*+b+b^*\|\le\|u_\theta+u_\theta^*+v_\theta+v_\theta^*\|=4/c_\theta$. Applying this to $(\bar\zeta u,\bar\eta v)$ for $(\zeta,\eta)\in\bT^2$ and compressing, we get $\Re(\zeta J_n^*+\eta B_\beta^*)\preceq(2/c_\theta)I$. Let $x=(x_0,\dots,x_{n-1})\in\bR^n$ with $x_k=\sqrt{2/(n+1)}\,\sin(\pi(k+1)/(n+1))$, so that $\|x\|=1$, since $\sum_{j=1}^{n}\sin^2\frac{j\pi}{n+1}=\frac{n+1}2$ by $\sin^2\alpha=\frac12(1-\cos2\alpha)$ and $\sum_{j=0}^{n}\cos\frac{2\pi j}{n+1}=0$. Let $\Lambda=\diag(x_0,\dots,x_{n-1})$. Then $Y=(2/c_\theta)\Lambda^2$, $M_1=\Lambda J_n^*\Lambda$ and $M_2=\Lambda B_\beta^*\Lambda$ satisfy \eqref{eq:A1}, since $Y-\Re(\zeta M_1+\eta M_2)=\Lambda\bigl((2/c_\theta)I-\Re(\zeta J_n^*+\eta B_\beta^*)\bigr)\Lambda$. Moreover, $\tr Y=2/c_\theta$ and $\tr(M_1J_n)=\tr(M_2B_\beta)=\sum_{k=1}^{n-1}x_{k-1}x_k=\cos(\pi/(n+1))$. By Lemma~\ref{lem:A1}, $c(J_n,B_\beta)\ge\cos(\pi/(n+1))\,c_\theta$. So $\gamma_n=\sup\{c(J_n,U^*J_nU): U \in \mathbb{M}_n \text{ unitary}\}\ge\cos(\pi/(n+1))\,c_\theta$ for every $\theta$, and hence $\gamma_n\ge\cos(\pi/(n+1))\,c^\star$.
\end{proof}

We now turn to the Fourier matrices, which are non-diagonal unitaries. Let $p\in\bZ$ be coprime to $n$, let $\omega=e^{2\pi i/n}$, and let $F_p\in\bM_n$ be the matrix with entries $(F_p)_{jk}=\omega^{pjk}/\sqrt n$ for $0\le j,k\le n-1$. Since $\omega^{pl}\ne1$ for $0<l<n$, the columns of $F_p$ are orthonormal, so $F_p$ is unitary.

\begin{proposition}\label{prop:fourier}
Let $n\ge2$, let $p\in\bZ$ be coprime to $n$, and let $\theta=2\pi p/n$. Then
\[
\Bigl(1-\frac1n\Bigr)c_\theta\le c(J_n,F_p^*J_nF_p)\le c_\theta.
\]
Consequently, if $(n_j,p_j)$ are pairs of coprime integers with $n_j\ge2$, $n_j\to\infty$ and $2\pi p_j/n_j\to\vartheta\in\bR$, then $c(J_{n_j},F_{p_j}^*J_{n_j}F_{p_j})\to c_\vartheta$, where $F_{p_j}\in\bM_{n_j}$.
\end{proposition}

\begin{proof}
Write $X=X_n$, $Z=Z_n$, $E_0=e_0e_0^*$, $f=F_p^*e_0$ and $B=F_p^*J_nF_p$. Then $f=\frac1{\sqrt n}(e_0+\dots+e_{n-1})$ and, with indices modulo $n$, $XF_pe_k=\frac1{\sqrt n}\sum_j\omega^{pjk}e_{j-1}=\omega^{pk}F_pe_k$, so $F_p^*XF_p=Z^p$. Since $J_n=X(I-E_0)$ and $F_p^*E_0F_p=ff^*$, we get $B=Z^p(I-ff^*)$. Moreover, $XZ=\omega ZX$ gives $XZ^p=e^{i\theta}Z^pX$.

For the upper bound, let $X'=X(I-2E_0)$ and $Z'=F_p^*X'F_p=Z^p(I-2ff^*)$. Then $X'$ and $Z'$ are unitaries and $J_n=\frac12(X+X')$, so
\[
(J_n,B)=\tfrac12(X,Z')+\tfrac12(X',Z^p).
\]
Since $E_0$ commutes with $Z^p$, and $ff^*$ commutes with $X$ because $Xf=f$, we obtain $X'Z^p=e^{i\theta}Z^pX'$ and $XZ'=e^{i\theta}Z'X$. Thus $(Z^p,X')$ and $(Z',X)$ are pairs of $e^{i\theta}$-commuting unitaries. By the definition of $c_\theta$, after interchanging $N_1$ and $N_2$ in \eqref{eq:adm}, we get $c(X',Z^p)\le c_\theta$ and $c(X,Z')\le c_\theta$. By Lemma~\ref{lem:attain}, both pairs lie in $\cD_{c_\theta}$, and hence so does $(J_n,B)$, by Lemma~\ref{lem:convex}. Thus $c(J_n,B)\le c_\theta$.

For the lower bound, let $(\zeta,\eta)\in\bT^2$. The unitaries $\bar\eta Z^p$ and $\bar\zeta X$ are $e^{i\theta}$-commuting, so, as in the proof of Proposition~\ref{prop:qcomm}, $\|\bar\zeta X+\zeta X^*+\bar\eta Z^p+\eta Z^{-p}\|\le4/c_\theta$. Hence $Y=(2/c_\theta)I$, $M_1=X^*$ and $M_2=Z^{-p}$ satisfy \eqref{eq:A1}. Moreover, $\tr Y=2n/c_\theta$, $\tr(M_1J_n)=\tr(I-E_0)=n-1$ and $\tr(M_2B)=\tr(I-ff^*)=n-1$. By Lemma~\ref{lem:A1}, $c(J_n,B)\ge(1-\frac1n)\,c_\theta$.

Finally, $\vartheta\mapsto c_\vartheta$ is continuous by \cite[Corollary~3.4]{GS22}, which gives the last statement.
\end{proof}

\begin{remark}\label{rem:numerics}
We computed $c(J_n,B_\beta)$ numerically as follows. By Proposition~\ref{prop:sharp}, $c(J_n,B_\beta)$ is the maximum of the bound of Lemma~\ref{lem:A1} over $Y,M_1,M_2$, which is a semidefinite program. We imposed \eqref{eq:A1} at finitely many points of $\bT^2$, solved this program, and then maximized over $\beta$. So the computed values are approximations, and they are not used in any proof; a notebook reproducing them is available from the authors. For $n=24,32,40,48,64$ and $128$, the phases $\beta$ for which the computed value of $c(J_n,B_\beta)$ is largest have nearly constant increments $\beta_{k+1}-\beta_k$ for $n/4\le k\le3n/4$, taken modulo $360^\circ$ and up to sign. The mean of these increments lies between $148.9^\circ$ and $149.8^\circ$; it is approximately $148.95^\circ$ for $n=64$ and $149.13^\circ$ for $n=128$. These values are close to the silver mean $\theta_s=360^\circ(\sqrt2-1)\approx149.12^\circ$. The computed values approach $c_{\theta_s}\approx1.5437772$ from below, in accordance with Proposition~\ref{prop:qcomm}. In our numerical searches (diagonal $U$ for $n\le48$, and arbitrary $U$ for $n\le8$, using Proposition~\ref{prop:sharp}), no pair $(J_n,U^*J_nU)$ or $(X_n,U^*X_nU)$ had a computed commuting dilation constant above $c_{\theta_s}$. For some small $n$, non-diagonal unitaries gave larger computed values than diagonal ones; for instance, the computed value of $c(J_5,F_2^*J_5F_2)$ is about $1.4470$, while the largest value we found for diagonal $U\in\bM_5$ is about $1.4143$. This suggests that $c(J_n,U^*J_nU)\le c_{\theta_s}$ for all $n$ and $U$, and hence, by Theorem~\ref{thm:limit} and Proposition~\ref{prop:lower}, that $C_2=c_{\theta_s}$; in particular, $\pi/2$ is not probably the exact value of $C_2$.
\end{remark}

By Theorem~\ref{thm:limit}, Proposition~\ref{prop:lower} and \eqref{eq:gamma}, $C_2=c^\star$ if and only if $c(J_n,U^*J_nU)\le c^\star$ for all $n$ and all unitaries $U\in\bM_n$, and also if and only if $c(X_m,U^*X_mU)\le c^\star$ for all $m$ and all unitaries $U\in\bM_m$. Thus, the determination of $C_2$ reduces to a problem about a single Jordan block, which raises the following question.

\begin{question}\label{q:jordan}
Is $c(J_n,U^*J_nU)\le c^\star$ for every $n\in\bN$ and every unitary $U\in\bM_n$?
\end{question}

In view of Remark~\ref{rem:numerics}, we also ask the following question.

\begin{question}\label{q:diagonal}
Is $\sup_{n\in\bN}\sup\bigl\{c(J_n,U^*J_nU):U\in\bM_n\text{ diagonal unitary}\bigr\}=C_2$? In other words, is the universal commuting dilation constant determined by the pairs $(S,D^*SD)$, where $S$ is the backward shift and $D$ is a diagonal unitary?
\end{question}

\section*{Declaration of AI use}
The authors acknowledge the use of AI to explore proof strategies, to survey the relevant literature, to refine the English, to edit the \LaTeX\ source, and to write Python code for the numerical computations. All mathematical arguments, computations and references were verified by the authors, who take full responsibility for the content of this article.

\section*{Acknowledgments}
The research of the first-named author is
supported by the UGC through a Senior Research Fellowship (NTA Ref. No.: 221610063640).

\end{document}